\documentclass[11pt,a4paper]{article}
\usepackage[T1]{fontenc}
\usepackage{lmodern,microtype}
\usepackage[margin=27mm]{geometry}
\usepackage{amsmath,amssymb,amsthm,mathtools,mathrsfs}
\usepackage{needspace}
\usepackage{xcolor}
\usepackage[colorlinks=true,linkcolor=blue!45!black,citecolor=blue!45!black,urlcolor=blue!45!black]{hyperref}
\hypersetup{pdftitle={Slow-Disperser Selection in Finite Communities},pdfauthor={Xing Liang and Linfeng Xu}}
\numberwithin{equation}{section}
\newtheorem{theorem}{Theorem}[section]
\newtheorem{lemma}[theorem]{Lemma}
\newtheorem{proposition}[theorem]{Proposition}
\newtheorem{corollary}[theorem]{Corollary}
\theoremstyle{remark}
\newtheorem{remark}[theorem]{Remark}
\newcommand{\av}[1]{\left\langle #1\right\rangle}
\newcommand{\norm}[1]{\left\|#1\right\|}
\newcommand{\R}{\mathbb R}
\newcommand{\Om}{\Omega}
\newcommand{\clOm}{\overline\Omega}
\newcommand{\dd}{\,\mathrm d}

\newcommand{\G}{\mathsf G}
\newcommand{\FF}{\mathsf F}
\newcommand{\WW}{\mathsf W}
\allowdisplaybreaks[2]
\title{Slow-Disperser Selection: Sufficiently Fast Competitors or Weak Spatial Heterogeneity}
\author{%
  Xing Liang\thanks{School of Mathematical Sciences, University of Science and Technology of China, Hefei, Anhui 230026, China.
  \textit{Email address}: \texttt{xliang@ustc.edu.cn}. Corresponding author. Supported by XDB0900 and NSFC grants 12331006, 12531008.}
  \and
  Linfeng Xu\thanks{School of Mathematical Sciences, University of Science and Technology of China, Hefei, Anhui 230026, China.
  \textit{Email address}: \texttt{xlf\_hzfy@mail.ustc.edu.cn}.}%
}
\date{}
\begin{document}
\maketitle
\begin{abstract}
We study competition among finitely many species that differ only in their diffusion rates and share a spatially heterogeneous, time-independent habitat. For any fixed two distinct smallest diffusion rates, we prove that the slowest species excludes all competitors when every remaining diffusion rate is sufficiently large. We also prove slowest-species selection under sufficiently weak spatial heterogeneity for any fixed finite list of distinct diffusion rates. 
\end{abstract}

\section{Introduction}\label{sec:introduction}
In ecological studies, a fundamental question is how spatial heterogeneity influences the evolution of dispersal strategies. In particular, can slower passive dispersal be advantageous even in the absence of an explicit cost of movement? One possible explanation is that faster dispersal may increase exposure to habitats with unfavorable local growth conditions.

Mathematical studies have provided rigorous support for the advantage of slower dispersal in spatially heterogeneous environments. Hastings~\cite{Hastings} established an invasion advantage for slower dispersal, while Dockery, Hutson, Mischaikow, and Pernarowski~\cite{Dockery} proved global competitive exclusion for two competing species and conjectured that the same principle holds for any finite number of species. The extension to multiple species, however, raises a genuinely dynamical question: local invasion criteria and the nonexistence of coexistence equilibria involving distinct diffusion rates do not, by themselves, rule out nonstationary coexistence. Moreover, species sharing the same diffusion rate may coexist at equilibrium.

Let $u_i(t,x)$ denote the density of species $i$ at time $t$ and position $x$. We study the system
\begin{equation}\label{system}
\begin{cases}
 \partial_t u_i(t,x)=d_i\Delta u_i(t,x)+u_i(t,x)\Bigl(m(x)-\sum_{j=1}^N u_j(t,x)\Bigr),
 &t>0,\quad x\in\Om,\quad 1\leq i\leq N,\\
 \partial_\nu u_i(t,x)=0,
 &t>0,\quad x\in\partial\Om,\\
 u_i(0,x)=u_{i,0}(x)\ge0, &x\in\clOm.
\end{cases}
\end{equation}
Here $N\ge2$ is the number of species, $u_{i,0}\in C(\clOm)$, and $\Delta$ acts on the spatial variable $x\in\Om\subset\R^r$. Unless stated otherwise, our assumptions are
\begin{equation}\label{assumptions}
\begin{gathered}
 \Om\text{ bounded and connected, with }C^{2+\alpha}\text{ boundary},\quad 0<\alpha<1,\\
 m(\cdot)\in C^\alpha(\clOm),\qquad m(\cdot)\text{ nonconstant},\qquad
 M\coloneqq \av{m(\cdot)}\geq0,\qquad 0<d_1\leq\cdots\leq d_N.
\end{gathered}
\end{equation}
Here $M$ is the spatial average of $m$. We label the species in nondecreasing order of their diffusion rates, so that $d_1\leq\cdots\leq d_N$, and write $D_N\coloneqq(d_1,\ldots,d_N)$ for the resulting vector. For $d>0$, let $\theta_d(\cdot)$ be the unique positive solution of
\begin{equation}\label{logistic}
 d\Delta\theta_d(\cdot)+\theta_d(\cdot)(m(\cdot)-\theta_d(\cdot))=0\quad\hbox{in }\Om,
 \qquad \partial_\nu\theta_d(\cdot)=0\quad\hbox{on }\partial\Om.
\end{equation}
For the two global selection results, we impose distinct diffusion rates:
\begin{equation}\label{distinctrates}
 0<d_1<\cdots<d_N.
\end{equation}
Under this convention, write $E_i\coloneqq (0,\ldots,\theta_{d_i}(\cdot),\ldots,0)$ and $E_0\coloneqq 0$. The following property $\G_N$ means that every solution with $u_{1,0}\not\equiv0$ satisfies
\begin{equation}\label{propertyG}
 \G_N:\qquad
 (u_1(t,\cdot),\ldots,u_N(t,\cdot))\longrightarrow E_1
 \quad\hbox{in }C(\clOm)^N\quad(t\to\infty).
\end{equation}
Repeated diffusion rates are treated by aggregation, with the corresponding conclusion selecting the entire slowest diffusion class. The componentwise extinction estimate used below allows repeated rates directly, including repeated minimum rates.

It is worth noting that time-periodic resource environments may favor faster dispersal or permit coexistence~\cite{HMP}, while directed movement can lead to additional dynamical outcomes~\cite{LouMunther}. Neither mechanism is included in~\eqref{system}.

Cantrell and Lam~\cite{CantrellLam} proved Hausdorff openness of the finite diffusion sets admitting the ordered equilibrium Morse decomposition. Their two-cluster corollary applies to arbitrary finite sets of distinct rates near two prescribed positive centers. Lam and Lou~\cite{LamLou} established exclusion for arbitrary finite communities with distinct rates when every diffusion rate exceeds a common threshold and $M>0$, with a threshold independent of community size. Mazari~\cite{Mazari} studied large-diffusion steady states and stability in a broader model allowing species-dependent resource distributions. We distinguish these results both by their hypotheses and by whether they concern equilibria or all positive trajectories.

Our first main result fixes the two smallest diffusion rates and assumes that all remaining diffusion rates are sufficiently large. The slowest species then excludes every competitor whenever $u_{1,0}\not\equiv0$.

\begin{theorem}[Global selection with two fixed diffusion rates]\label{thm:twofixed}
Under the standing assumptions on $m(\cdot)$ and $\Omega$, fix an integer $N\geq3$ and $d_1>0$. There exists a threshold
\[
 d_{\mathrm{fast}}=d_{\mathrm{fast}}(N,d_1,m,\Omega)>d_1
\]
with the following property. For every diffusion vector $D_N$ with
$d_1<d_2<\cdots<d_N$ satisfying
\begin{equation}\label{eq:FN}
 \FF_N:\qquad d_3\geq d_{\mathrm{fast}},
\end{equation}
property $\G_N$ holds. The threshold is independent of $d_2$ and the remaining diffusion rates.
\end{theorem}

Comparing with the result of Lam and Lou~\cite{LamLou} , here for $N=3$, only the fastest species needs a sufficiently large diffusion rate and for $N>3$, the first two rates can remain fixed while all rates from $d_3$ onward exceed the same threshold. 

Repeated rates are treated by standard aggregation. If $\delta_1<\cdots<\delta_q$ are the distinct rates, set $I_\alpha\coloneqq \{i:d_i=\delta_\alpha\}$ and $U_\alpha(t,\cdot)\coloneqq \sum_{i\in I_\alpha}u_i(t,\cdot)$. The class totals satisfy the same competition system with $N$ replaced by $q$. Whenever an exclusion criterion gives $U_1(t,\cdot)\to\theta_{\delta_1}(\cdot)$ and $U_\alpha(t,\cdot)\to0$ for $\alpha>1$, an auxiliary ratio argument yields
\begin{equation}\label{intro:classlimits}
 u_i(t,\cdot)\longrightarrow c_i\theta_{\delta_1}(\cdot)\quad(i\in I_1),
 \qquad u_i(t,\cdot)\longrightarrow0\quad(i\notin I_1),
 \qquad c_i\geq0,\quad\sum_{i\in I_1}c_i=1.
\end{equation}
For $i\in I_1$, we have $c_i>0$ if and only if $u_{i,0}\not\equiv0$. These constants depend on the trajectory and may not equal the initial mass fractions. The ratio estimate for species with the same diffusion rate is proved in Lemma~\ref{grp:synchronization}.

Our second main result establishes selection under weak spatial heterogeneity for an arbitrary fixed finite list of distinct diffusion rates. The estimates for relative growth rates are uniform in the proportions of the species, even as some of these proportions approach zero.

\Needspace{17\baselineskip}
\begin{theorem}[Weak-heterogeneity criterion $\WW_N$]\label{wN:thm}\label{thm:W}
Let $N\geq2$ be finite and fix
\[
 0<d_1<\cdots<d_N,\qquad m_0>0,
 \qquad h(\cdot)\in C^\alpha(\clOm),\quad \av{h(\cdot)}=0,\quad h(\cdot)\not\equiv0.
\]
There exists $\varepsilon_0=\varepsilon_0(D_N,m_0,h,\Om)>0$ with the following property. Assume
\begin{equation}\label{eq:weakresource}
 \WW_N:\qquad m(x)=m_0+\varepsilon h(x),\qquad 0<|\varepsilon|<\varepsilon_0.
\end {equation}
Then $\G_N$ holds. 
\end{theorem}

Sections~\ref{sec:fastN} and~\ref{wN:sec} give the proofs of Theorems~\ref{thm:twofixed} and~\ref{wN:thm}, respectively. Section~\ref{sec:discussion} compares the two results with earlier work.

\subsection{Notation for the proofs}\label{sec:notation}

\begin{description}
\item[Spatial averages and norms.]
For a continuous spatial function $v$, we write
$\av{v}\coloneqq |\Om|^{-1}\int_\Om v(x)\dd x$,
$\norm{v}_2\coloneqq\av{|v|^2}^{1/2}$, and
$\norm{v}_\infty\coloneqq\sup_{x\in\clOm}|v(x)|$.
For a vector of functions we take the maximum of the component sup norms.
A spatial average at time $t$ is always taken with $t$ fixed.

\item[Density and growth.]
$S(t,x)\coloneqq\sum_j u_j(t,x)$ is the total density at $x$, and
$f(t,x)\coloneqq m(x)-S(t,x)$ is the per capita growth rate due to reproduction and competition at that point.
The spatial arithmetic mean of the density of species $i$ is $A_i(t)\coloneqq\av{u_i(t,\cdot)}$.
If $u_{i,0}\not\equiv0$, then $u_i(t,\cdot)>0$ for $t>0$, and its spatial geometric mean is $\exp\!\bigl(\av{\log u_i(t,\cdot)}\bigr)$.
For such $i$ and $t$, we use
\[
 w_i(t,x)\coloneqq \frac{u_i(t,x)}{A_i(t)},\qquad
 g_i(t)\coloneqq \frac{d}{dt}\log A_i(t).
\]
Thus $w_i$ describes the spatial profile relative to its mean, and $g_i$ measures the relative growth of that mean.

\item[Species proportions.]
$A(t)\coloneqq\sum_i A_i(t)=\av{S(t,\cdot)}$ is the mean total density.
When $A(t)>0$, $\bar p_i(t)\coloneqq A_i(t)/A(t)$ is the fraction of the total population belonging to species $i$. The vector $\bar p(t)\coloneqq(\bar p_1(t),\ldots,\bar p_N(t))$ belongs to the closed simplex
\[
 \Sigma_N\coloneqq\bigl\{\xi\in[0,1]^N:\ \textstyle\sum_i\xi_i=1\bigr\}.
\]
We use $\xi$ for an arbitrary vector in this simplex, including its boundary.
An unqualified sum over species runs from $1$ to $N$.

\item[Deviations under weak heterogeneity.]
For $m=m_0+\varepsilon h$ and positive species densities, put
\[
 r_0(t)\coloneqq A(t)-m_0,\qquad \eta_i(t,x)\coloneqq w_i(t,x)-1,\qquad
 Z(t,x)\coloneqq S(t,x)/A(t)-1.
\]
The scalar $r_0$ measures the departure of the total mean from $m_0$.
The functions $\eta_i$ and $Z$ give the relative deviations from the spatial mean for species $i$ and for the whole population, respectively.
To control the mean and the profiles together, we set $\eta\coloneqq(\eta_1,\ldots,\eta_N)$ and $\Phi(t)\coloneqq(r_0(t),\eta(t,\cdot))\in\mathbb R\times C(\clOm)^N$ and use
\[
 \norm{\Phi(t)}\coloneqq\max\!\left\{|A(t)-m_0|,\ \max_{1\le i\le N}\norm{w_i(t,\cdot)-1}_\infty\right\}.
\]

\item[Principal eigenvalue.]
For $d>0$ and $q\in C(\clOm)$, $\mu(d,q)$ is the largest eigenvalue of $d\Delta+q(x)$ with homogeneous Neumann boundary conditions. Its eigenfunction can be chosen strictly positive. In a fixed environment with per capita growth rate $q$, $\mu(d,q)$ gives the growth exponent of a rare population with diffusion rate $d$.
\end{description}

\section{Proof of Theorem~\ref{thm:twofixed}: two fixed rates and fast competitors}\label{sec:fastN}

\noindent\textbf{Outline of the proof.}\quad
To prove extinction of a fast species $i$, we compare its spatial arithmetic mean
$\av{u_i}$ with the spatial geometric mean $\exp(\av{\log u_1})$ of the slowest species.
The common term $\av{m-S}$ cancels when we subtract their logarithmic growth rates.
Fast diffusion leaves an error of order $1/d_i$ in the first rate
(Lemma~\ref{lem:shapeN}), while the second gains $d_1\av{|\nabla\log u_1|^2}$,
whose integral over each unit interval starting at $t\ge3$ has a uniform positive lower bound
(Lemma~\ref{lem:fisherN}). For sufficiently large $d_i$, the ratio therefore decreases
by a fixed factor over each such interval, giving exponential extinction
(Proposition~\ref{prop:uniformfastN}). Once species $3,\ldots,N$ die out, the positive
invasion eigenvalue at $E_2$ gives persistence of species~$1$. Compactness, the
two-species theorem of Dockery et al.~\cite{Dockery}, and local stability of $E_1$
then give convergence of the full solution.

\begin{lemma}[Standard equilibrium and invasion properties]\label{lem:basic}
Under~\eqref{assumptions}, the solution of \eqref{logistic} $\theta_d(\cdot)$ exists, is unique and nonconstant. If the rates also satisfy~\eqref{distinctrates}, the only nonnegative equilibria of~\eqref{system} are $E_0,E_1,\ldots,E_N$, and $E_1$ is locally exponentially asymptotically stable. For every $d>d_1$, the principal Neumann eigenvalue satisfies $\mu(d,m(\cdot)-\theta_{d_1}(\cdot))<0$ and  $\mu(d_1,m(\cdot)-\theta_{d_1}(\cdot))=0$.
\end{lemma}
The conclusion about the equilibrium and invasion properties in this lemma are classical; see~\cite{Dockery} and~\cite[Lemma~4.2]{CantrellLam}. The local stability assertion uses the standard semilinear parabolic stability theory in~\cite{Lunardi}.

\begin{lemma}[Global existence, positivity, and compactness]\label{lem:solutions}
Under~\eqref{assumptions}, system~\eqref{system} with any nonnegative initial state in $C(\clOm)^N$ admits a unique global nonnegative solution, which is classical for $t>0$. If $u_{i,0}\equiv0$, then $u_i(t,\cdot)\equiv0$ for all $t\ge0$. For every $i$ with $u_{i,0}\not\equiv0$, we have $u_i(t,x)>0$ for all $x\in\clOm$ and $t>0$. After a fixed positive waiting time, each component has an upper bound independent of the initial data. For every fixed diffusion vector and every $\tau>0$, the set
\[
 \bigl\{(u_1(t,\cdot),\ldots,u_N(t,\cdot)):t\geq\tau\bigr\}
\]
is precompact in $C(\clOm)^N$.
\end{lemma}
The assertions in this lemma follow directly from the standard parabolic existence and regularity theory in~\cite{Lunardi,Lieberman}, together with scalar logistic comparison and the strong maximum principle.

For the two-species system with $d_1<d_2$, every solution with $u_{1,0}\not\equiv0$ converges to $E_1$ by the theorem of Dockery et al.~\cite{Dockery}, recalled in~\cite[Theorem~1.1]{CantrellLam}.

To prove Theorem~\ref{thm:twofixed}, we first derive a uniform componentwise extinction estimate and then establish persistence of the slowest species and convergence of the full trajectory. The extinction estimate itself does not require convergence or persistence of the surviving populations.

For the extinction estimates, fix $N\geq3$ and $d_1>0$, and allow repeated diffusion rates. The normalized-profile bound below also holds for $N=2$ and will be used in Section~\ref{wN:sec}.

 
Set $m_+\coloneqq \max_{\overline\Omega}m(\cdot)>0$ and
\[
 K\coloneqq \frac{m_+}{1-e^{-m_+}},\qquad
 B\coloneqq \|m(\cdot)\|_\infty+NK.
\]
Scalar logistic comparison gives $u_i(t,\cdot)\leq K$ for $t\geq1$, independently of the initial data. Then $|f(t,\cdot)|\leq B$ for $t\geq1$.
For each $i$ with $u_{i,0}\not\equiv0$ and $t>0$, spatial integration of~\eqref{system} and the Neumann boundary condition give
\begin{equation}\label{eq:mean-growth}
 g_i(t)=\frac{1}{A_i(t)}\frac{d}{dt}A_i(t)=\av{w_i(t,\cdot)f(t,\cdot)}.
\end{equation}
Differentiating the normalized profile in time then gives
\begin{equation}\label{eq:normalizedN}
 \partial_t w_i=d_i\Delta w_i+w_i\bigl(f-\av{w_i f}\bigr),\qquad \av{w_i}=1 .
\end{equation}

In what follows, we provide two lemmas on the uniform normalized-profile bounds and uniform time-averaged Fisher-information bound. The choice of constants on about time $t$ in both lemmas is just for ease of writing. 

\begin{lemma}[Uniform normalized-profile bounds]\label{lem:shapeN}
Fix $N\ge2$ and $d_1>0$. There exist constants $C\ge1$ and $C_0>0$,
depending only on $N,d_1,m,\Omega$, such that for every ordered diffusion
vector $D_N$ with first entry $d_1$ and every $i$ with $u_{i,0}\not\equiv0$,
\begin{equation}\label{eq:shapeN}
 C^{-1}\le w_i(t,x)\le C,\qquad
 \|w_i(t,\cdot)-1\|_\infty\le \frac{C_0}{d_i},
 \qquad x\in\clOm,\quad t\ge3.
\end{equation}
\end{lemma}
\begin{proof}
Fix $i$ with $u_{i,0}\not\equiv0$, so that
$A_i(t)>0$ for all $t>0$. Set $h_i\coloneqq d_1/d_i$ and
$v_i(s,x)\coloneqq u_i(1+h_i s,x)$. Then
\[
 \partial_s v_i=d_1\Delta v_i+h_i f(1+h_i s,x)v_i,
 \qquad \partial_\nu v_i=0.
\]
Since $0<h_i\le1$ and $|f(t,x)|\le B$ for $t\ge1$, the rescaled
equation has fixed diffusion coefficient $d_1$ and a zeroth-order
coefficient bounded in absolute value by $B$. The Harnack inequality
for the Neumann problem (see, e.g., \cite[Theorem~1.2.6]{LamLouBook})
therefore gives a constant $C\ge1$, depending only on $\Omega,d_1,B$,
such that
\[
 \max_{\overline{\Omega}}v_i(s,\cdot)
 \le C\min_{\overline{\Omega}}v_i(s,\cdot),\qquad s\ge1.
\]
For $t\ge2$ we have $s=(t-1)/h_i\ge1$. Since $A_i(t)$ lies between
the spatial minimum and maximum of $u_i(t,\cdot)$, it follows that
$C^{-1}\le w_i(t,x)\le C$ for all $x\in\overline{\Omega}$ and $t\ge2$.

In particular, $\|w_i(t,\cdot)-1\|_\infty\le C-1$ for $t\ge2$.
Since $\av{w_i}=1$, both $w_i-1$ and the reaction term
$G_i\coloneqq w_i(f-\av{w_i f})$ have zero spatial mean, and
$\|G_i(t,\cdot)\|_\infty\le2B C$ for $t\ge2$.
On functions of zero mean, the Neumann heat semigroup has
$L^\infty$ operator norm at most $C_H e^{-\kappa s}$ at time $s$,
where $C_H,\kappa>0$ depend only on $\Omega$. The variation-of-constants formula
for~\eqref{eq:normalizedN} on $[t-1,t]$ gives, for $t\ge3$,
\[
 \|w_i(t,\cdot)-1\|_\infty
 \le C_H(C-1)e^{-\kappa d_i}
   +2C_H B C\int_0^1 e^{-\kappa d_i s}\,ds
 \le \frac{C_0}{d_i},
\]
where $C_0\coloneqq C_H(C-1+2B C)/\kappa$. Thus the constants in~\eqref{eq:shapeN} can be chosen uniformly over resources with a common upper bound for $|f|$ on $[1,\infty)\times\clOm$.
\end{proof}
\begin{lemma}[Uniform time-averaged Fisher-information bound]\label{lem:fisherN}
Fix $N$ and $d_1>0$. There exists $c_*>0$, depending only on
$N,d_1,m,\Omega$, such that every solution of~\eqref{system} with
$u_{1,0}\not\equiv0$ satisfies
\begin{equation}\label{eq:fisherN}
 \int_t^{t+1}\av{|\nabla\log w_1(s,\cdot)|^2}\,ds\ge c_*,
 \qquad t\ge3.
\end{equation}
The bound is uniform in the initial data and in the remaining rates $d_i\ge d_1$.
\end{lemma}
\begin{proof}
Suppose, to contrary, the conclusion does not hold. Choose solutions $u^{(j)}$ with initial densities
$u_{i,0}^{(j)}\coloneqq u_i^{(j)}(0,\cdot)$ satisfying $u_{1,0}^{(j)}\not\equiv0$, diffusion rates
$d_1=d_{1,j}\le\cdots\le d_{N,j}$, and $t_j\ge3$ such that
the integral in~\eqref{eq:fisherN} over $[t_j,t_j+1]$ is less
than $1/j$. Set
\[
 u_{i,j}(t,x)\coloneqq u_i^{(j)}(t_j+t-3,x),\qquad 2\le t\le5,
\]
and denote the corresponding mean, growth coefficient, and normalized profile by $A_{i,j}$, $f_j$, and $w_{i,j}$, respectively. The profile is used only for $u_{i,0}^{(j)}\not\equiv0$.
Since $[3,4]$ corresponds to $[t_j,t_j+1]$ under this
translation, we have
\begin{equation}\label{eq:fisher-vanishing}
 \int_3^4\av{|\nabla\log w_{1,j}(t,\cdot)|^2}\,dt
 \longrightarrow0 .
\end{equation}

On $[2,5]$ the original time is at least $2$. Thus $0\le u_{i,j}\le K$,
$|f_j|\le B$, and the proof of Lemma~\ref{lem:shapeN} gives
$w_{i,j}\le C$. On $[3,4]$ the original time is at least $3$, so the
lemma gives both estimates
\[
 C^{-1}\le w_{i,j}(t,x)\le C,\qquad
 \|w_{i,j}(t,\cdot)-1\|_\infty\le\frac{C_0}{d_{i,j}},
 \qquad (t,x)\in[3,4]\times\clOm.
\]
The constants are independent of $j$. Since $N$ is finite, we may pass to a subsequence on which the index set
$J\coloneqq\{i:u_{i,0}^{(j)}\not\equiv0\}$ is independent of $j$ and
\[
 d_{i,j}\longrightarrow\delta_i\in[d_1,\infty],
 \qquad \delta_1=d_1.
\]
All subsequent sums over species are taken over $i\in J$.

Taking the spatial average of the equation for $u_{i,j}$ and using
the homogeneous Neumann boundary condition gives
\[
 \frac{d}{dt}A_{i,j}(t)
 =\av{u_{i,j}(t,\cdot)f_j(t,\cdot)}
 =A_{i,j}(t)\av{w_{i,j}(t,\cdot)f_j(t,\cdot)}.
\]
The averages are bounded by $K$ and their time derivatives by $KB$.
Hence, along a common subsequence, $A_{i,j}\to A_i$ uniformly on
$[3,4]$ for every $i\in J$.

If $\delta_i=\infty$, the bound $C_0/d_{i,j}\to0$ gives
$w_{i,j}\to1$ uniformly on $[3,4]\times\clOm$.
Consider the case where $\delta_i<\infty$. Since $\av{w_{i,j}(t,\cdot)}=1$, the reaction
term in the normalized equation satisfies
\[
 \left|w_{i,j}(t,x)
 \left(f_j(t,x)-\av{w_{i,j}(t,\cdot)f_j(t,\cdot)}\right)\right|
 \le 2BC
 \qquad\text{on }[2,5]\times\clOm.
\]
Parabolic estimates up to the Neumann boundary give
equicontinuity of $w_{i,j}$ on $[3,4]\times\clOm$. After passing to a further common subsequence, we therefore have
\[
 w_{i,j}\longrightarrow w_i
 \quad\text{uniformly on }[3,4]\times\clOm
\]
for every $i\in J$, with $\av{w_i(t,\cdot)}=1$.

It follows that $f_j$ converges uniformly on $[3,4]\times\clOm$ to
\[
 f(t,x)\coloneqq m(x)-\sum_i A_i(t)w_i(t,x).
\]
Passing to the limit in the integral form of the averaged equation gives
\begin{equation}\label{eq:limit-averagesN}
 \frac{d}{dt}A_i(t)
 =A_i(t)\av{w_i(t,\cdot)f(t,\cdot)},\qquad t\in[3,4].
\end{equation}
For $\delta_i<\infty$, passing to the limit of the
normalized equation also gives
\begin{equation}\label{eq:limit-normalizedN}
 \partial_t w_i(t,x)
 =\delta_i\Delta w_i(t,x)
  +w_i(t,x)\bigl(f(t,x)-\av{w_i(t,\cdot)f(t,\cdot)}\bigr)
\end{equation}
in $(3,4)\times\Omega$, with $\partial_\nu w_i=0$ on $(3,4)\times\partial\Omega$.

We now apply~\eqref{eq:fisher-vanishing} to the first species $i=1$.
Since $\av{w_{1,j}(t,\cdot)}=1$ and
$\nabla w_{1,j}=w_{1,j}\nabla\log w_{1,j}$, Poincar\'e's inequality
and the bound $w_{1,j}\le C$ give
\[
 \begin{aligned}
 \int_3^4\av{|w_{1,j}-1|^2}\,dt
 &\le C_P\int_3^4\av{|\nabla w_{1,j}|^2}\,dt \\
 &\le C_P C^2\int_3^4\av{|\nabla\log w_{1,j}|^2}\,dt
 \longrightarrow0,
 \end{aligned}
\]
where $C_P$ is the Poincar\'e constant of $\Omega$. Uniform convergence
now gives $w_1\equiv1$ on $[3,4]\times\clOm$. Taking $i=1$
in~\eqref{eq:limit-normalizedN} gives $f(t,x)=\av{f(t,\cdot)}$ for
$(t,x)\in(3,4)\times\Omega$. By continuity, this identity holds throughout
$[3,4]\times\clOm$.

Since $M=\av m$ and $\av{w_i(t,\cdot)}=1$, the definition of $f$ gives
\(
 \av{f(t,\cdot)}=M-\sum_{i\in J} A_i(t).
\)
Moreover, $\sum_{i\in J} A_i(3)>0$. Otherwise all $A_i(3)$ would vanish,
giving $m(x)=f(3,x)=\av{f(3,\cdot)}$ for every $x$, contrary to the
assumption that $m$ is nonconstant.

Define the integrating factor
\[
 g(t)\coloneqq \exp\!\left(-\int_3^t\av{f(s,\cdot)}\,ds\right).
\]
Then $g(3)=1$ and $\frac{d}{dt}g(t)=-\av{f(t,\cdot)}g(t)$.
Since $f$ is spatially constant, \eqref{eq:limit-averagesN} gives
$\frac{d}{dt}A_i(t)=\av{f(t,\cdot)}A_i(t)$. Thus
\[
 \frac{d}{dt}\bigl(g(t)A_i(t)\bigr)
 =-\av{f(t,\cdot)}g(t)A_i(t)
   +g(t)\av{f(t,\cdot)}A_i(t)=0.
\]
It follows that $g(t)A_i(t)=A_i(3)$ and hence
\[
 \frac{d}{dt}g(t)+Mg(t)
 =\bigl(M-\av{f(t,\cdot)}\bigr)g(t)
 =g(t)\sum_i A_i(t)
 =\sum_i A_i(3).
\]

Consider the Neumann eigenvalue problem
\[
 -\Delta e=\kappa e \quad\text{in }\Omega,\qquad
 \partial_\nu e=0 \quad\text{on }\partial\Omega.
\]
Since $m-M$ has zero mean and is nonzero, completeness of the Neumann
eigenfunctions in $L^2$ gives an eigenfunction $e$ with $\kappa>0$ such that
\[
 \av e=0,\qquad \av{me}=\av{(m-M)e}\ne0.
\]
For $\delta_i<\infty$, substituting $f(t,x)=\av{f(t,\cdot)}$ and
$\av{w_i(t,\cdot)}=1$ in~\eqref{eq:limit-normalizedN} gives
$\partial_t w_i=\delta_i\Delta w_i$. Testing this equation against
$e$ and using the Neumann boundary conditions yields
\[
 \frac{d}{dt}\av{w_i(t,\cdot)e}
 =-\kappa\delta_i\av{w_i(t,\cdot)e}.
\]
Consequently,
\[
 \av{w_i(t,\cdot)e}
 =\av{w_i(3,\cdot)e}\exp\!\bigl(-\kappa\delta_i(t-3)\bigr).
\]
For $\delta_i=\infty$, we have $w_i\equiv1$, so
$\av{w_i(t,\cdot)e}=0$.

Finally, multiply
\[
 \sum_i A_i(t)w_i(t,x)=m(x)-\av{f(t,\cdot)}
\]
by $e(x)$ and take the spatial average. Since $\av e=0$, multiplying
the resulting identity by $g(t)$ and using $g(t)A_i(t)=A_i(3)$ gives
\[
 g(t)\av{me}
 =\sum_{\substack{i\in J\\\delta_i<\infty}} A_i(3)\av{w_i(3,\cdot)e}
   \exp\!\bigl(-\kappa\delta_i(t-3)\bigr).
\]
Applying $\frac{d}{dt}+M$ to both sides yields
\[
 \av{me}\sum_i A_i(3)
 =\sum_{\substack{i\in J\\\delta_i<\infty}}
   (M-\kappa\delta_i)A_i(3)\av{w_i(3,\cdot)e}
   \exp\!\bigl(-\kappa\delta_i(t-3)\bigr),
 \qquad t\in[3,4].
\]
The left-hand side is a nonzero constant. After terms with equal
diffusion rates are grouped, the right-hand side is a linear combination
of exponentials with distinct, strictly negative exponents. Together
with the constant function, these exponentials are linearly independent
on $(3,4)$. This contradiction proves the lemma.
\end{proof}



\begin{proposition}[Uniform extinction of sufficiently fast species]\label{prop:uniformfastN}
Under the standing assumptions on $m(\cdot)$ and $\Omega$, fix an integer $N\geq3$ and $d_1>0$. There exist constants
\[
 d_{\mathrm{fast}}=d_{\mathrm{fast}}(N,d_1,m,\Omega)>d_1,\qquad
 \gamma=\gamma(N,d_1,m,\Omega)>0
\]
with the following property for every ordered diffusion vector $D_N$ with first entry $d_1$.
Suppose that $u_{j,0}\not\equiv0$ for at least one index $j$ with $d_j=d_1$. Then every component satisfying $d_i\geq d_{\mathrm{fast}}$ obeys
\begin{equation}\label{eq:fastNdecay}
 \|u_i(t,\cdot)\|_{C(\overline\Omega)}\leq C_i e^{-\gamma t},\qquad t\geq1,
\end{equation}
where $C_i$ depends on the initial data and the fixed vector $D_N$.\end{proposition}
\begin{proof}
Relabel the species with diffusion rate $d_1$ so that $u_{1,0}\not\equiv0$.
Fix a competitor $i$ with $d_i>d_1$. If $u_{i,0}\equiv0$, then $u_i(t,\cdot)\equiv0$ for all $t\ge0$ and the estimate follows.
For $u_{i,0}\not\equiv0$, both $u_i(t,x)$ and $u_1(t,x)$ are positive for $x\in\clOm$ and $t>0$ by Lemma~\ref{lem:solutions}. Define
\[
 R_i(t)\coloneqq \log A_i(t)-\av{\log u_1(t,\cdot)},\qquad
 I_1(t)\coloneqq \av{|\nabla\log w_1(t,\cdot)|^2}.
\]
The logarithmic equation and integration by parts give
\begin{equation}\label{eq:logcomparisonN}
 \frac{d}{dt}\av{\log u_1(t,\cdot)}=d_1 I_1(t)+\av{f(t,\cdot)},
 \qquad \frac{d}{dt}R_i(t)=\av{f(t,\cdot)(w_i(t,\cdot)-1)}-d_1 I_1(t).
\end{equation}
For every $t\ge3$, Lemma~\ref{lem:shapeN}
gives $|\av{f(w_i-1)}|\le B C_0/d_i$ on $[t,t+1]$.
Integrating~\eqref{eq:logcomparisonN} on this interval and using
Lemma~\ref{lem:fisherN} gives
\[
 R_i(t+1)-R_i(t)\le B C_0/d_i-d_1c_*.
\]
Choose
\[
 d_{\mathrm{fast}}\coloneqq \max\{d_1+1,\,2B C_0/(d_1c_*)\},\qquad
 \gamma\coloneqq d_1c_*/2 .
\]
If $d_i\ge d_{\mathrm{fast}}$, the decrement on every full unit interval starting
at or after $3$ is at least $\gamma$. 
For $t\ge3$, write $t=s+n$, where $3\le s<4$ and $n$ is a
nonnegative integer. Iterating $R_i(s+1)\le R_i(s)-\gamma$
over $n$ unit intervals gives
\[
 R_i(t)\le R_i(s)-n\gamma
 =-\gamma t+R_i(s)+\gamma s
 \le -\gamma t+\max_{3\le r\le4}\bigl(R_i(r)+\gamma r\bigr).
\]
Since $u_1\le K$ and $\|u_i(t,\cdot)\|_\infty\le C A_i(t)
\le C K e^{R_i(t)}$ for $t\ge3$, this proves~\eqref{eq:fastNdecay}
there. On $1\le t\le3$ we already have $\|u_i(t,\cdot)\|_\infty\le K$,
so increasing the prefactor $C_i$ to at least $K e^{3\gamma}$ proves
the stated estimate for all $t\ge1$.
\end{proof}

The constant $c_*$ in Lemma~\ref{lem:fisherN} is obtained by compactness. Consequently, the displayed construction of $d_{\mathrm{fast}}$ is qualitative and does not provide an explicit numerical bound. Its uniformity in all diffusion rates above the fixed minimum is the point needed for Theorem~\ref{thm:twofixed}.

We now complete the proof of Theorem~\ref{thm:twofixed} by reducing to two populations.

\begin{proof}[Proof of Theorem~\ref{thm:twofixed}]
Choose $d_{\mathrm{fast}}$ as in Proposition~\ref{prop:uniformfastN}. Under \eqref{eq:FN}, that proposition implies that all components with indices $i\geq3$ tend to zero exponentially. Put $\rho_2(t,\cdot)\coloneqq \sum_{i=3}^N u_i(t,\cdot)$.

For every $\eta>0$, scalar upper comparison gives, for all sufficiently large $t$,
\[
 u_2(t,\cdot)+\rho_2(t,\cdot)\leq\theta_{d_2}(\cdot)+\eta.
\]
The principal Neumann eigenvalue of $d_1\Delta+m(\cdot)-\theta_{d_2}(\cdot)$ is strictly positive, (see e.g.\cite[Lemma~2.1]{Dockery}). Choose $0<\eta<\mu(d_1,m(\cdot)-\theta_{d_2}(\cdot))$. The scalar logistic equation with resource $m(\cdot)-\theta_{d_2}(\cdot)-\eta$ supplies a positive lower comparison solution for $u_1(t,\cdot)$ for all sufficiently large $t$. It follows that
\begin{equation}\label{eq:persistenceF_N}
 \liminf_{t\to\infty}\min_{\overline\Omega}u_1(t,\cdot)>0.
\end{equation}
For this fixed diffusion vector, the solution trajectory has a nonempty compact invariant omega-limit set, contained in the face $u_3(t,\cdot)=\cdots=u_N(t,\cdot)=0$ and bounded away from $u_1(t,\cdot)=0$. The two-species exclusion theorem of Dockery et al.~\cite{Dockery} implies that the trajectory through every point of this set with $u_2(t,\cdot)>0$ converges to $E_1$; on the face $u_2(t,\cdot)=0$, the same conclusion follows from scalar logistic convergence. Thus $E_1$ belongs to the omega-limit set. Its local asymptotic stability in the full $N$-species system implies convergence of the original trajectory to $E_1$. Indeed, the principal Neumann eigenvalues $\mu(d_i,m(\cdot)-\theta_{d_1}(\cdot))$ of all invader operators are strictly negative, so the resident stable linearization and the invader operators form a stable triangular linearization. Once the original trajectory enters an attracting neighborhood of $E_1$, convergence follows.
\end{proof}

Summing~\eqref{system} over the species in $I_\alpha$ gives the equation for their total density
\begin{equation}\label{grp:system}
 \partial_t U_\alpha(t,\cdot)=\delta_\alpha\Delta U_\alpha(t,\cdot)+
 U_\alpha(t,\cdot)\left(m(\cdot)-\sum_{\beta=1}^qU_\beta\right),
 \qquad \partial_\nu U_\alpha(t,\cdot)=0.
\end{equation}
This standard aggregation is explicit in Cantrell and Lam~\cite[Section 1.4, equations (1.7)--(1.8), and Remark 1.7]{CantrellLam}. Every extinction or selection result for distinct rates therefore applies directly to the class totals. The constants in the fast-extinction estimate can use the number $q$ of classes rather than their multiplicities. A further elementary argument recovers the limiting density of each member; aggregation alone determines only their sum.

\begin{lemma}[Recovery of individual densities]\label{grp:synchronization}
For every class $I_\alpha$ with $u_{j,0}\not\equiv0$ for at least one $j\in I_\alpha$, there are constants $c_i\geq0$, $i\in I_\alpha$, with $\sum_{i\in I_\alpha}c_i=1$, such that
\begin{equation}\label{grp:sync}
 \max_{i\in I_\alpha}\left\|\frac{u_i(t,\cdot)}{U_\alpha(t,\cdot)}-c_i\right\|_\infty
 \leq C e^{-\kappa t}
\end{equation}
for all sufficiently large $t$, for some $C,\kappa>0$. Moreover, $c_i>0$ precisely when $u_{i,0}\not\equiv0$. The assertion does not require persistence of $U_\alpha(t,\cdot)$.
\end{lemma}
\begin{proof}
Write $U(t,\cdot)\coloneqq U_\alpha(t,\cdot)$. We have $|f(t,\cdot)|\leq B$ for all sufficiently large $t$. The functions $U(t,\cdot)$ and $u_i(t,\cdot)$, $i\in I_\alpha$, solve the same linear equation $\partial_t v(t,\cdot)=\delta_\alpha\Delta v(t,\cdot)+f(t,\cdot)v(t,\cdot)$. Its unit-time evolution kernel satisfies
\[
 e^{-B}h(x,y)\leq K_t(x,y)\leq e^Bh(x,y),
 \qquad 0<h_-\leq h(x,y)\leq h_+<\infty,
\]
where $h(\cdot,\cdot)$ is the unit-time Neumann heat kernel for $\delta_\alpha\Delta$; connectedness of $\Om$ gives $h_->0$. For $p_i(t,\cdot)\coloneqq u_i(t,\cdot)/U(t,\cdot)$, positivity and the evolution formula give
\[
 p_i(t+1,x)=\int_\Om p_i(t,y)P_t(x,\dd y),\qquad
 P_t(x,\dd y)\coloneqq \frac{K_t(x,y)U(t,y)\dd y}{U(t+1,x)}.
\]
Each $P_t(x,\cdot)$ is a probability measure. Since
$U(t+1,x)\leq e^Bh_+\int_\Om U(t,y)\dd y$, it satisfies
\[
 P_t(x,\dd y)\geq\eta\,\frac{U(t,y)\dd y}{\int_\Om U(t,\cdot)},
 \qquad \eta\coloneqq \min\{1/2,e^{-2B}h_-/h_+\}>0.
\]
The measure on the right is independent of $x$. Subtracting this common part yields
$\operatorname{osc}p_i(t+1,\cdot)\leq(1-\eta)\operatorname{osc}p_i(t,\cdot)$.
Fix $s>0$. Since $u_i$ and $U$ solve the same linear equation, the comparison principle gives
\[
 \Bigl(\min_{y\in\clOm}p_i(s,y)\Bigr)U(t,x)
 \leq u_i(t,x)\leq
 \Bigl(\max_{y\in\clOm}p_i(s,y)\Bigr)U(t,x)
 \qquad (t\geq s,\ x\in\clOm).
\]
Dividing by $U(t,x)>0$ shows that the spatial minimum of $p_i$ is nondecreasing and its spatial maximum is nonincreasing. Their gap contracts exponentially, so both converge to the same $c_i$ and~\eqref{grp:sync} follows. The ratios sum to one. If $u_{i,0}\not\equiv0$, then $\min_{\clOm}p_i(s,\cdot)>0$ for each $s>0$, so $c_i>0$. If $u_{i,0}\equiv0$, then $p_i(t,\cdot)\equiv0$ for every $t>0$ and $c_i=0$.
\end{proof}

\begin{corollary}[Individual limits in the slowest diffusion class]\label{cor:slowestclass}
Assume~\eqref{assumptions}. If $U_1(0,\cdot)\not\equiv0$ and
$U_1(t,\cdot)\to\theta_{\delta_1}$ in $C(\clOm)$ as $t\to\infty$,
then there are constants $c_i\ge0$, $i\in I_1$, such that
\begin{equation}\label{grp:individuallimit}
 u_i(t,\cdot)\longrightarrow c_i\theta_{\delta_1}
 \quad\text{in }C(\clOm)\quad\text{for each }i\in I_1.
\end{equation}
These constants satisfy $\sum_{i\in I_1}c_i=1$, and $c_i>0$ precisely
when $u_{i,0}\not\equiv0$.
\end{corollary}
\begin{proof}
Multiply the uniform convergence $u_i(t,\cdot)/U_1(t,\cdot)\to c_i$
from Lemma~\ref{grp:synchronization} by $U_1(t,\cdot)\to\theta_{\delta_1}$
to obtain~\eqref{grp:individuallimit}.
\end{proof}

\section{Proof of Theorem~\ref{wN:thm}: weak spatial heterogeneity}\label{wN:sec}

\noindent\textbf{Outline of the proof.}\quad
We first explain how weak spatial heterogeneity gives the slowest species a growth advantage.
We compare the logarithmic growth rates of the spatial means $A_i$.
By Lemma~\ref{wN:evolution}, the difference between the rates for species $i$ and $j$
is $\av{(w_i-w_j)f}$.
Lemma~\ref{wN:globalentry} shows that for every positive solution there exists $t>0$ such that
$\sum_i A_i(t)$ is close to $m_0$ and each $w_i(t,\cdot)$ is uniformly close to~$1$.
After the solution reaches this neighborhood, the decay estimate for fixed species
proportions (Lemma~\ref{wN:normal}) gives the expansion in Lemma~\ref{wN:localtrack}.
To first order in $\varepsilon$, the deviations $w_i-1$ have a common spatial shape
with amplitude proportional to $1/d_i$. Inserting this expansion into the growth-rate
difference gives the slowest species a positive advantage of order $\varepsilon^2$,
uniformly in the species proportions (Lemma~\ref{wN:growthgap}). Thus $A_j/A_1$ decays
exponentially for each $j>1$ with $u_{j,0}\not\equiv0$, and scalar logistic comparison gives
$u_1(t,\cdot)\to\theta_{d_1}$.

Fix $0<d_1<\cdots<d_N$ and let $m=m_0+\varepsilon h$ as in~\eqref{eq:weakresource}.
In the lemmas below we assume that all species have strictly positive initial densities,
\[
 u_{i,0}(x)>0\qquad (x\in\clOm,\ 1\le i\le N).
\]
When $\varepsilon=0$, each spatially constant state whose densities sum to $m_0$ is an equilibrium. To see how weak heterogeneity selects among these states, we track the total abundance, the species proportions, and the deviations of their spatial profiles from constants.

The quantities in Section~\ref{sec:notation} satisfy
\begin{equation}\label{wN:variables}
 S=A(1+Z),\qquad Z=\sum_i\bar p_i\eta_i,\qquad \av{\eta_i}=\av Z=0 .
\end{equation}
The weighted sum follows by summing $u_i=A_i(1+\eta_i)$ over the species.
The bounds in Lemmas~\ref{wN:normal} and~\ref{wN:growthgap} are uniform in the species proportions.

\begin{lemma}[Evolution of species proportions and spatial profiles]\label{wN:evolution}
For $t>0$, the quantities $g_i$, $\bar p_i$, $r_0$, and $\eta_i$ satisfy
\begin{align}
 g_i&=-r_0+\varepsilon\av{h\eta_i}-A\av{\eta_i Z},\label{wN:g}\\
 \frac{d}{dt}\bar{p}_i(t)&=\bar{p}_i\Bigl(g_i-\sum_j \bar{p}_jg_j\Bigr),\label{wN:p}\\
 \frac{d}{dt}r_0(t)&=-m_0r_0-r_0^2+A\varepsilon\av{hZ}-A^2\av{Z^2},\label{wN:r}\\
 \partial_t\eta_i&=d_i\Delta\eta_i-m_0 Z+\varepsilon h+\mathcal N_i,
 \qquad \partial_\nu\eta_i=0\ \text{on }\partial\Om.\label{wN:eta}
\end{align}
Write $\mathcal N\coloneqq (\mathcal N_1,\ldots,\mathcal N_N)$ for the remainder in~\eqref{wN:eta}. There exist $C,\delta>0$ such that whenever $\norm{\Phi(t)}\le\delta$,
\begin{equation}\label{wN:nonlinear}
 \begin{aligned}
 \norm{\mathcal N(t,\cdot)}_\infty
 &\le C\bigl(|\varepsilon|+\norm{\Phi(t)}\bigr)\norm{\Phi(t)},\\
 \left|\frac{d \bar{p}}{dt}(t)\right|
 &\le C\bigl(|\varepsilon|+\norm{\eta(t,\cdot)}_\infty\bigr)\norm{\eta(t,\cdot)}_\infty .
 \end{aligned}
\end{equation}
Here and below, $|v|\coloneqq\max_{1\le i\le N}|v_i|$ for $v\in\mathbb R^N$.
The constants $C$ and $\delta$ depend only on $N$, $D_N$, $m_0$, $h$, and $\Om$.
Moreover, for each $0<\beta<1$ and all sufficiently small $|\varepsilon|$,
\begin{equation}\label{wN:shape}
 \norm{w_i(t,\cdot)}_{C^\beta(\clOm)}\le C_\beta
 \qquad (1\le i\le N,\ t\ge3).
\end{equation}
Here $C_\beta$ is independent of $\varepsilon$ and the initial densities.
\end{lemma}

\begin{proof}
By~\eqref{wN:variables}, $f=-r_0+\varepsilon h-AZ$. In~\eqref{eq:mean-growth}, substitute $w_i=1+\eta_i$ and use $\av h=\av{\eta_i}=\av Z=0$ to obtain~\eqref{wN:g}. Differentiating $\bar{p}_i=A_i/A$ gives~\eqref{wN:p}. For~\eqref{wN:r}, sum~\eqref{wN:g} with weights $\bar{p}_i$ and use $\frac{d}{dt}r_0(t)=A\sum_i \bar{p}_i g_i$.

The normalized equation~\eqref{eq:normalizedN} gives
$\partial_t\eta_i=d_i\Delta\eta_i+(1+\eta_i)(f-g_i)$.
Inserting the expression for $f$ and collecting terms gives~\eqref{wN:eta} with
\[
 \mathcal N_i\coloneqq \eta_i(\varepsilon h-AZ)-r_0 Z-(1+\eta_i)(g_i+r_0).
\]
Since $Z$ is a weighted average of the $\eta_i$, we have $\norm{Z}_\infty\le\norm{\eta}_\infty$. For $\norm{\Phi(t)}$ small, $A=m_0+r_0$ is bounded, and~\eqref{wN:g} gives
\[
 \max_i|g_i+r_0|\le C\bigl(|\varepsilon|+\norm{\eta}_\infty\bigr)\norm{\eta}_\infty .
\]
The formula for $\mathcal N_i$ now gives the first bound in~\eqref{wN:nonlinear}. For the second, the common term $-r_0$ cancels in~\eqref{wN:p}, so $|\frac{d}{dt}\bar{p}_i(t)|\le 2\bar{p}_i\max_j|g_j+r_0|$.

The first estimate in~\eqref{eq:shapeN} of Lemma~\ref{lem:shapeN} gives the two-sided bound for $w_i$. It is uniform in $\varepsilon$ here. Indeed, for $|\varepsilon|\norm{h}_\infty\le m_0/2$, we have $\norm{m}_\infty\le 3m_0/2$, so the bound $B$ for $|f|$ in Section~\ref{sec:fastN} can be chosen independently of $\varepsilon$.

To prove~\eqref{wN:shape}, fix $0<\beta<1$. As shown in the proof of Lemma~\ref{lem:shapeN}, both $w_i$ and the reaction term $w_i(f-\av{w_i f})$ in~\eqref{eq:normalizedN} are uniformly bounded for $t\ge2$. For the fixed rates $d_1,\ldots,d_N$, the Neumann heat semigroup satisfies $\norm{e^{s d_i\Delta}}_{C(\clOm)\to C^\beta(\clOm)}\le C_\beta s^{-\beta/2}$ for $0<s\le1$. Since $s^{-\beta/2}$ is integrable at zero, the variation-of-constants formula on $[t-1,t]$ gives~\eqref{wN:shape} for $t\ge3$.
\end{proof}

Let $X_0\coloneqq \{z\in C(\clOm):\av{z}=0\}$. An element of $X_0^N$ is a continuous vector-valued function $\zeta=(\zeta_1,\ldots,\zeta_N)\colon\clOm\to\mathbb R^N$ with $\av{\zeta_i}=0$ for each $i$. For each fixed $\xi\in\Sigma_N$, define  $L(\xi)= (L(\xi)_1, L(\xi)_2,\cdots, L(\xi)_N) $  with
\[
 (L(\xi)\zeta)_i\coloneqq d_i\Delta\zeta_i-m_0\sum_j \xi_j\zeta_j,
 \qquad 1\leq i\leq N.
\]
\begin{lemma}[Uniform decay at fixed species proportions]\label{wN:normal}
There are $K_0\geq1$ and $\gamma_0>0$ such that
\begin{equation}\label{wN:semigroup}
 \norm{e^{tL(\xi)}}_{X_0^N\to X_0^N}\leq K_0e^{-\gamma_0t}
 \qquad(t\geq0, \xi\in\Sigma_N).
\end{equation}
\end{lemma}

\begin{proof}
Let $\kappa_1>0$ be the first positive eigenvalue of $-\Delta$ with homogeneous Neumann boundary conditions. Fix
\[
 0<\rho\leq\min\{1,d_1\kappa_1/(m_0N)\},\qquad
 E_{\xi}(t)\coloneqq \sum_i(\xi_i+\rho)\norm{\eta_i(t,\cdot)}_2^2.
\]
For fixed $\xi\in\Sigma_N$ and a solution $\eta$ of $\partial_t\eta=L(\xi)\eta$, put $Y(t,\cdot)\coloneqq \sum_i\eta_i(t,\cdot)$ and $Z_\xi(t,\cdot)\coloneqq \sum_i \xi_i\eta_i(t,\cdot)$. Since all components have zero mean, integration by parts, Poincar\'e's inequality, and Young's inequality give
\begin{align*}
 \frac12\frac{d}{dt}E_{\xi}(t)
 &\leq-d_1\kappa_1E_{\xi}-m_0\norm{Z_\xi(t,\cdot)}_2^2-m_0\rho\av{Y(t,\cdot)Z_\xi(t,\cdot)}\\
 &\leq-d_1\kappa_1E_{\xi}+\tfrac12m_0\rho^2\norm{Y(t,\cdot)}_2^2\\
 &\leq-\bigl(d_1\kappa_1-\tfrac12m_0N\rho\bigr)E_{\xi}
 \leq-\tfrac12d_1\kappa_1E_{\xi}.
\end{align*}
Here $\rho^2\norm{Y(t,\cdot)}_2^2\leq N\rho E_{\xi}$. The energy is uniformly equivalent to the product $L^2$ norm, because
$\rho\leq \xi_i+\rho\leq1+\rho$ even when $\xi_i=0$.

On the last unit of time, factor out the same Neumann heat operator
$e^{(d_1/2)\Delta}$ from every component. This is possible because it commutes
with all component heat operators and the constant coupling matrix
$-m_0\mathbf1\xi^T$, where $\mathbf1\coloneqq(1,\ldots,1)^T$.
The remaining evolution has diffusion rates $d_i-d_1/2$ and the same coupling.
It has norm at most $e^{m_0}$ in $\max_i\norm{v_i}_2$, by heat contractivity,
$\norm{\sum_j\xi_jv_j}_2\le\max_j\norm{v_j}_2$, and Gronwall's inequality.
The scalar $L^2$-to-$C(\clOm)$ heat estimate
(see e.g. \cite[Corollary~1.2.8, with $p=2$]{LamLouBook}), and the energy bound above now give, for $t\ge1$,
\[
 \norm{\eta(t,\cdot)}_\infty
 \le C\max_i\norm{\eta_i(t-1,\cdot)}_2
 \le C e^{-d_1\kappa_1(t-1)/2}\norm{\eta(0,\cdot)}_\infty .
\]
For $0\le t\le1$, heat contractivity and Gronwall's inequality in the maximum
norm give $\norm{\eta(t,\cdot)}_\infty\le e^{m_0t}\norm{\eta(0,\cdot)}_\infty$.
Together these bounds prove~\eqref{wN:semigroup}, uniformly in $\xi$.
\end{proof}

For $\xi\in\Sigma_N$, put
\[
 \sigma(\xi)\coloneqq \sum_{i=1}^N\frac{\xi_i}{d_i}\in[1/d_N,1/d_1].
\]
For $\sigma$ in this interval, let $\psi_\sigma$ solve the Neumann problem
\begin{equation}\label{wN:resolvent}
 (-\Delta+m_0\sigma)\psi_\sigma=h\quad\text{in }\Om,\qquad
 \partial_\nu\psi_\sigma=0\quad\text{on }\partial\Om.
\end{equation}

\begin{lemma}[Profile expansion after entry]\label{wN:localtrack}
There exist $a_0,C>0$ and $0<\varepsilon_*<1$, depending only on $N,D_N,m_0,h,\Om$, with the following property.
For each $0<|\varepsilon|<\varepsilon_*$ there is a waiting time $s_\varepsilon\ge0$, depending only on $|\varepsilon|$, $N$, $D_N$, $m_0$, $h$, and $\Om$.
Suppose that at some time $T$ the solution satisfies
\[
 |A(T)-m_0|\le a_0,\qquad \max_{1\le i\le N}\norm{w_i(T,\cdot)-1}_\infty\le a_0 .
\]
Then for every $t\ge T+s_\varepsilon$,
\begin{equation}\label{wN:tracking}
 \max_{1\le i\le N}
 \norm{\eta_i(t,\cdot)-\varepsilon\frac{\psi_{\sigma(\bar p(t))}}{d_i}}_\infty
 +|r_0(t)|+\left|\frac{d\bar p}{dt}(t)\right|
 \le C\varepsilon^2 .
\end{equation}
\end{lemma}

\begin{proof}
Choose $\tau>0$ so that
\[
 \max\{e^{-m_0\tau},\,K_0e^{-\gamma_0\tau}\}\leq\tfrac18,
\]
where $K_0,\gamma_0$ are given by Lemma~\ref{wN:normal}. Take $|\varepsilon|\le\delta$, where $\delta>0$ will be chosen below. Fix $t$ and $s\in[0,\tau]$. We temporarily assume that $\norm{\Phi(t+v)}\le\delta$ for all $0\le v\le s$. We will use a first-exit argument to show that this bound holds throughout $[t,t+\tau]$ whenever $\norm{\Phi(t)}\le a_0$.

In the scalar equation~\eqref{wN:r}, the terms after $-m_0r_0$ have absolute value at most $C\delta\norm{\Phi(t+v)}$ at time $t+v$, since $A=m_0+r_0$ and $\norm{Z}_\infty\le\norm{\eta}_\infty$. The integrating factor $e^{m_0t}$ therefore gives
\[
 |r_0(t+s)|\le e^{-m_0s}|r_0(t)|
   +C\delta\int_0^s e^{-m_0(s-v)}\norm{\Phi(t+v)}\,dv .
\]

In the profile equation~\eqref{wN:eta}, fix $\xi=\bar{p}(t)$ at the left endpoint. Integrating the bound for $d\bar p/dt$ in~\eqref{wN:nonlinear} gives $|\bar{p}(t+v)-\xi|\le C\tau\delta^2$ for $0\le v\le s$. By the definition of $L(\xi)$,
\[
 \norm{L(\bar{p}(t+v))-L(\xi)}_{X_0^N\to X_0^N}
 \le m_0 N|\bar{p}(t+v)-\xi|\le C\tau\delta^2.
\]
The forcing in the equation with fixed operator $L(\xi)$ is thus the sum of $\varepsilon h\mathbf1$, $\mathcal N$, and $(L(\bar{p}(t+v))-L(\xi))\eta$, evaluated at time $t+v$. Using~\eqref{wN:nonlinear} and~\eqref{wN:semigroup} in the variation-of-constants formula gives
\[
 \begin{aligned}
 \norm{\eta(t+s,\cdot)}_\infty
 &\le K_0e^{-\gamma_0s}\norm{\eta(t,\cdot)}_\infty+C_\tau|\varepsilon|\\
 &\quad+CK_0(\delta+\tau\delta^2)
    \int_0^s e^{-\gamma_0(s-v)}\norm{\Phi(t+v)}\,dv .
 \end{aligned}
\]

Both integrals are bounded by $\tau\sup_{0\le v\le s}\norm{\Phi(t+v)}$. By the definition of $\norm{\Phi(t+s)}$, we can take the maximum of the two estimates and absorb the integral terms by choosing $CK_0\tau(\delta+\tau\delta^2)\le1/2$. This gives the first estimate below for every such $s$. If the temporary assumption holds up to $s=\tau$, both initial-value terms at that endpoint have coefficient at most $1/8$. Substitution of the first estimate into the integrals at $s=\tau$ then gives the second estimate after a further decrease of $\delta$.
\begin{align}
 \sup_{0\leq v\leq s}\norm{\Phi(t+v)}
 &\leq 2K_0\norm{\Phi(t)}+C_\tau|\varepsilon|,\label{wN:blocksup}\\
 \norm{\Phi(t+\tau)}
 &\leq\tfrac14\norm{\Phi(t)}+C_\tau|\varepsilon|.
 \label{wN:blockend}
\end{align}

To remove the temporary assumption, set $a_0\coloneqq \delta/(4K_0)$ and decrease $|\varepsilon|$ so that
$C_\tau|\varepsilon|\leq\min\{3a_0/4,\delta/4\}$.
If $\norm{\Phi(t)}\le a_0$ and the norm first reaches $\delta$ at $t+s$ with $s\le\tau$, then~\eqref{wN:blocksup} gives $\delta\le 2K_0a_0+\delta/4=3\delta/4$, a contradiction. By continuity the bound therefore holds throughout $[t,t+\tau]$. The endpoint estimate gives $\norm{\Phi(t+\tau)}\le a_0$, so iteration from $T$ yields
\[
 \norm{\Phi(T+n\tau)}\le 4^{-n}a_0+\tfrac43 C_\tau|\varepsilon|
 \qquad(n\ge0).
\]
Let $n_\varepsilon$ be the least nonnegative integer with $4^{-n_\varepsilon}\le|\varepsilon|$ and set $t_1\coloneqq T+n_\varepsilon\tau$.
Using~\eqref{wN:blocksup} between successive endpoints gives
\begin{equation}\label{wN:firsttrack}
 \norm{\eta(t,\cdot)}_\infty+|r_0(t)|\le C|\varepsilon|
 \qquad(t\ge t_1).
\end{equation}
On this interval, \eqref{wN:nonlinear} gives $|d\bar p/dt|\le C\varepsilon^2$.
In~\eqref{wN:r}, the terms after $-(m_0+r_0)r_0$ are bounded by $C\varepsilon^2$.
Taking $\varepsilon_*$ small enough that $m_0+r_0\ge m_0/2$, scalar variation of constants gives
\[
 |r_0(t)|\le C|\varepsilon|e^{-m_0(t-t_1)/2}+C\varepsilon^2
 \qquad(t\ge t_1).
\]
Integrating~\eqref{wN:resolvent} over $\Om$ gives $\av{\psi_\sigma}=0$. Set $z(\cdot;\xi)\coloneqq (z_1(\cdot;\xi),\ldots,z_N(\cdot;\xi))$, where $z_i(\cdot;\xi)\coloneqq \psi_{\sigma(\xi)}/d_i$. On this compact positive interval the resolvent and its derivative with respect to $\sigma$ are uniformly bounded on $C(\clOm)$. Hence $z(\cdot;\xi)$ and its derivative with respect to $\xi$, denoted by $D_\xi z$, are uniformly bounded for $\xi\in\Sigma_N$. By construction,
$L(\xi)z(\cdot;\xi)+h(\cdot)\mathbf1=0$.
For $v(t,\cdot)\coloneqq \eta(t,\cdot)-\varepsilon z(\cdot;\bar{p}(t))$ we obtain
\[
 \partial_t v(t,\cdot)=L(\bar{p}(t))v(t,\cdot)+\mathcal N(t,\cdot)-\varepsilon (D_\xi z)(\cdot;\bar{p}(t))\,\frac{d \bar{p}}{dt}(t)
     =L(\bar{p}(t))v(t,\cdot)+O(\varepsilon^2).
\]
For $t\ge t_1$ we have $\norm{v(t,\cdot)}_\infty\le C|\varepsilon|$ by~\eqref{wN:firsttrack}.
On $[t,t+\tau]$ the change in $\bar p$ is at most $C\tau\varepsilon^2$, so freezing $L$ at $\bar p(t)$ adds a forcing of order $|\varepsilon|^3$.
By~\eqref{wN:semigroup} and variation of constants, for $0\le s\le\tau$,
\[
 \norm{v(t+s,\cdot)}_\infty
 \le K_0e^{-\gamma_0s}\norm{v(t,\cdot)}_\infty+C\varepsilon^2 .
\]
At $s=\tau$ the coefficient is at most $1/8$. Iterating for $n_\varepsilon$ more intervals reduces the initial $O(|\varepsilon|)$ term to $O(\varepsilon^2)$, and the same bound holds between all subsequent endpoints.
Taking $s_\varepsilon=n_\varepsilon\tau+\max\{n_\varepsilon\tau,(2/m_0)\log(1/|\varepsilon|)\}$ also makes the exponential term in the bound for $r_0$ at most $C\varepsilon^2$.
All constants are independent of $T$, the solution, and $\varepsilon$, which proves~\eqref{wN:tracking}.
\end{proof}

\begin{lemma}[Entry into the tracking neighborhood]\label{wN:globalentry}
Let $a_0$ be as in Lemma~\ref{wN:localtrack}. There exists $\varepsilon_{\rm E}>0$, depending only on $N$, $D_N$, $m_0$, $h$, and $\Om$, with the following property. Fix $0<|\varepsilon|<\varepsilon_{\rm E}$ and a positive solution.
For every $T>0$, there exists $t\ge T$ such that $\norm{\Phi(t)}\le a_0$.
\end{lemma}

\begin{proof}
Set $b\coloneqq m_0/N$ and define
\[
 \mathcal F(t)\coloneqq \sum_i\av{u_i(t,\cdot)-b-b\log(u_i(t,\cdot)/b)}\geq0,t>0.
\]
Direct differentiation and integration by parts yield
\begin{align}
 \frac{d}{dt}\mathcal F(t)
 &=-\sum_i d_i b\av{|\nabla\log w_i(t,\cdot)|^2}
   -\av{(S(t,\cdot)-m_0)^2}+\varepsilon\av{h(\cdot)(S(t,\cdot)-m_0)}\notag\\
 &\leq-\mathcal D(t)+\tfrac12\varepsilon^2\av{h(\cdot)^2},
 \label{wN:functional-bound}\\
 \mathcal D(t)
 &\coloneqq \sum_i d_i b\av{|\nabla\log w_i(t,\cdot)|^2}
     +\tfrac12\av{(S(t,\cdot)-m_0)^2}.\notag
\end{align}
Choose $C_1>\av{h(\cdot)^2}/2$. Fix $T>0$ and $0<|\varepsilon|<\varepsilon_{\rm E}$, with $\varepsilon_{\rm E}$ to be chosen below.
There exists $t\ge\max\{T,3\}$ such that $\mathcal D(t)\le C_1\varepsilon^2$.
Otherwise~\eqref{wN:functional-bound} would give
$\frac{d}{dt}\mathcal F(t)\le -(C_1-\av{h^2}/2)\varepsilon^2$ for all $t\ge\max\{T,3\}$, contradicting $\mathcal F\ge0$ after integration.

For such a $t$, the upper bound in~\eqref{eq:shapeN}, the spatial H\"older estimate~\eqref{wN:shape}, Poincar\'e's inequality, and interpolation imply
\begin{equation}\label{wN:entry}
 \norm{\eta_i(t,\cdot)}_2\leq C\mathcal D(t)^{1/2},\qquad
 \norm{\eta_i(t,\cdot)}_\infty\leq C\mathcal D(t)^{\beta/(r+2\beta)},
 \qquad |r_0(t)|\leq(2\mathcal D(t))^{1/2},
\end{equation}
where $r$ is the spatial dimension. For the first bound, use
$|\nabla w_i(t,\cdot)|\leq C|\nabla\log w_i(t,\cdot)|$ and $\av{w_i(t,\cdot)}=1$; the second is the $L^2$--$C^\beta$ interpolation inequality, and the last follows from
$r_0=\av{S(t,\cdot)-m_0}$.
Since $\mathcal D(t)\le C_1\varepsilon^2$ at this $t$, the right sides of~\eqref{wN:entry} tend to zero with $|\varepsilon|$, uniformly in the solution. Choosing $\varepsilon_{\rm E}$ so that the bounds for $\norm{\eta_i(t,\cdot)}_\infty$ and $|r_0(t)|$ are at most $a_0$ proves the assertion.
\end{proof}

\begin{lemma}[Relative growth rates under weak heterogeneity]\label{wN:growthgap}
There exist constants $\varepsilon_{\rm S}>0$ and $C>0$, depending only on $N$, $D_N$, $m_0$, $h$, and $\Om$, such that if $0<|\varepsilon|<\varepsilon_{\rm S}$, then every positive solution satisfies, for all $i,j$ and all sufficiently large $t$,
\begin{equation}\label{wN:selection}
 g_i(t)-g_j(t)
 =\varepsilon^2(d_i^{-1}-d_j^{-1})\mathcal B(\sigma(\bar{p}(t)))+O(|\varepsilon|^3),
 \qquad \mathcal B(\sigma)\coloneqq \av{|\nabla\psi_\sigma|^2}>0.
\end{equation}
For each such $\varepsilon$ and each positive solution, the remainder is bounded by $C|\varepsilon|^3$ for all $t\ge T+s_\varepsilon$, where $T$ is an entry time from Lemma~\ref{wN:globalentry} and $s_\varepsilon$ is as in Lemma~\ref{wN:localtrack}. Moreover, $\mathcal B(\sigma)\ge\mathcal B(1/d_1)>0$ throughout $[1/d_N,1/d_1]$.
\end{lemma}

\begin{proof}
Lemma~\ref{wN:globalentry} supplies an entry time, so Lemma~\ref{wN:localtrack} gives~\eqref{wN:tracking}. At time $t$, write $\sigma=\sigma(\bar p(t))$. Since $Z=\sum_i\bar p_i\eta_i$, the profile expansion gives
\[
 Z=\varepsilon\sigma\psi_\sigma+O(\varepsilon^2),\qquad
 \eta_i-\eta_j=\varepsilon(d_i^{-1}-d_j^{-1})\psi_\sigma+O(\varepsilon^2).
\]
Subtracting the two instances of~\eqref{wN:g} cancels $-r_0$. Substitution of these two expansions and $A=m_0+O(\varepsilon^2)$ gives~\eqref{wN:selection}, since
\[
 \mathcal B(\sigma)=\av{h(\cdot)\psi_\sigma}-m_0\sigma\av{\psi_\sigma^2},
\]
by multiplying \eqref{wN:resolvent} by $\psi_\sigma$. Its positivity follows because $h(\cdot)$ is nonzero and has zero mean. Continuity on the compact interval for $\sigma$ gives a positive minimum. Choose a real eigenbasis of $-\Delta$ with homogeneous Neumann boundary conditions, orthonormal for the averaged $L^2$ inner product. For its positive eigenvalues write $-\Delta e_\ell=\kappa_\ell e_\ell$, $\ell\geq1$. Since $\av{h}=0$, we have $h=\sum_{\ell\geq1}h_\ell e_\ell$ with $h_\ell\coloneqq \av{h e_\ell}$. Hence
\begin{equation}\label{wN:B}
 \mathcal B(\sigma)=\sum_{\ell\geq1}
 \frac{\kappa_\ell h_\ell^2}{(\kappa_\ell+m_0\sigma)^2}
 \geq \mathcal B(1/d_1)>0.
\end{equation}
\end{proof}

\begin{remark}\label{wN:scope}
When $\varepsilon=0$, every vector $m_0\xi$ with $\xi\in\Sigma_N$ is a spatially constant equilibrium with total density $m_0$. Weak spatial heterogeneity breaks this degeneracy at order $\varepsilon^2$. If $u_{i,0}\not\equiv0$ for some $i$, let $k\coloneqq\min\{i:u_{i,0}\not\equiv0\}$. Then~\eqref{wN:selection} gives species $k$ a uniform growth advantage over every species $j>k$ with $u_{j,0}\not\equiv0$. The proof establishes the assertion for each fixed finite list of distinct rates; the remainder estimate is not claimed to be proportional to $|d_i^{-1}-d_j^{-1}|$, so no threshold uniform in vanishing diffusion gaps follows from this argument.
\end{remark}

\begin{proof}[Proof of Theorem~\ref{wN:thm}]
By the strong maximum principle (Lemma~\ref{lem:solutions}), $u_i(t,x)>0$ for all $t>0$ and $x\in\clOm$ whenever $u_{i,0}\not\equiv0$.
For $u_{i,0}\equiv0$, the solution satisfies $u_i(t,\cdot)\equiv0$ for all $t\ge0$. Omitting these components and shifting the initial time, we may assume without loss of generality that all remaining initial densities are strictly positive.
If $u_{j,0}\equiv0$ for every $j>1$, scalar logistic convergence gives the result since $u_{1,0}\not\equiv0$.

Apply Lemma~\ref{wN:growthgap} to the subsystem indexed by $\{k:u_{k,0}\not\equiv0\}$, taking $i=1$ and any $j>1$ with $u_{j,0}\not\equiv0$. Then $d_1^{-1}-d_j^{-1}\ge d_1^{-1}-d_2^{-1}>0$. By~\eqref{wN:B}, the coefficient of $\varepsilon^2$ in~\eqref{wN:selection} is at least $(d_1^{-1}-d_2^{-1})\mathcal B(1/d_1)$. Only finitely many subsystems contain species~$1$ and a competitor, so we can choose a common $\varepsilon_0>0$ such that Lemma~\ref{wN:growthgap} applies and the cubic error is at most half this bound times $\varepsilon^2$ in each of them whenever $0<|\varepsilon|<\varepsilon_0$. For $0<|\varepsilon|<\varepsilon_0$ and all sufficiently large $t$, we obtain
\[
 \frac{d}{dt}\log\frac{A_1(t)}{A_j(t)}
 =g_1-g_j\geq \tfrac12\varepsilon^2(d_1^{-1}-d_2^{-1})\mathcal B(1/d_1)>0,
 \qquad (j>1,\ u_{j,0}\not\equiv0).
\]
Integration gives $A_j(t)/A_1(t)\to0$ exponentially. Since $A_1$ is bounded, $A_j(t)\to0$. By~\eqref{eq:shapeN}, $\norm{u_j(t,\cdot)}_\infty=A_j(t)\norm{w_j(t,\cdot)}_\infty\le C A_j(t)\to0$ for each such $j$.

To identify the remaining component, let $V(t,\cdot)\coloneqq \sum_{j>1}u_j(t,\cdot)\to0$. For every sufficiently small $\delta>0$, we have $0\leq V(t,\cdot)\leq\delta$ for all sufficiently large $t$, so $u_1(t,\cdot)$ lies between solutions of the scalar logistic equations with resources $m(\cdot)-\delta$ and $m(\cdot)$. We have chosen $\varepsilon_0$ small enough that $m(\cdot)\geq m_0/2$; hence both scalar equilibria are positive for sufficiently small $\delta$. Scalar convergence and continuity of the positive equilibrium as $\delta\downarrow0$ give
$u_1(t,\cdot)\to\theta_{d_1}(\cdot)$ uniformly.
\end{proof}

\section{Discussion}\label{sec:discussion}
Theorem~\ref{thm:twofixed} in this paper establishes global selection of the slowest species in a finite community with two arbitrary fixed smallest diffusion rates and all remaining rates sufficiently large. It applies to every nonnegative initial state with $u_{1,0}\not\equiv0$, including the case $u_{2,0}\equiv0$. The resource need not be weakly heterogeneous, and its spatial mean may be zero. The threshold for the remaining rates may depend on community size and the smallest rate, but is independent of the second-smallest rate and all diffusion gaps.

The proof separates a uniform extinction estimate from the subsequent convergence argument. Proposition~\ref{prop:uniformfastN} eliminates the fast components without assuming persistence or convergence of the survivors. Its normalized-profile estimates remain effective when a population becomes rare. After the fast components disappear, a positive principal Neumann eigenvalue at the second-species equilibrium gives persistence of the slowest population. The classical two-species theorem of Dockery et al.~\cite{Dockery}, together with local stability of the slowest-species equilibrium, then yields convergence of the original trajectory. Although the extinction threshold is uniform in the second-smallest rate, the persistence bound, waiting time, and full convergence rate are not claimed to be uniform as the two smallest rates approach one another.

Cantrell and Lam~\cite[Theorem~1.4]{CantrellLam} prove openness, in the Hausdorff metric, of the finite diffusion sets admitting the ordered equilibrium Morse decomposition. Their theorem includes perturbations of singleton and two-point sets, and their two-center corollary treats configurations near two prescribed positive centers. Theorem~\ref{thm:twofixed} in this paper instead keeps the two smallest rates fixed and permits all remaining rates to be arbitrarily large once they exceed a threshold. No upper bound or clustering requirement is imposed on those rates. Both results give global exclusion in their respective regimes; the distinction concerns the hypotheses and the permitted diffusion configurations. These descriptions alone do not establish an inclusion between the complete parameter regimes.

Lam and Lou~\cite[Theorem~1.9]{LamLou} prove global exclusion when $M>0$ and all distinct diffusion rates exceed a common threshold $B_0(m(\cdot),\Om)$ independent of the number of species. Our Theorem~\ref{thm:twofixed} also gives global exclusion, while allowing the two smallest rates to be arbitrary fixed positive numbers and permitting $M=0$. Its threshold for the remaining rates may depend on $N$ and $d_1$. Thus the two results differ in which rates must be large and in uniformity with respect to community size; their statements alone do not imply inclusion of one complete parameter regime in the other.

Theorem~\ref{wN:thm} in this paper varies the resource while keeping an arbitrary finite distinct diffusion vector fixed. This differs from perturbing a diffusion set for a fixed resource. The quoted all-fast theorem likewise does not directly yield this statement without additional control of its threshold as $m(\cdot)$ approaches a constant. For two species, global exclusion is already classical~\cite{Dockery}. For each fixed finite community, the estimates for the spatial profiles are uniform over the closed simplex $\Sigma_N$ of species proportions, and the heterogeneity threshold is independent of initial abundances. It makes no uniform claim as diffusion gaps vanish or the number of species grows. Aggregation extends both selection theorems to repeated diffusion rates, selecting the minimum-rate class whenever $u_{i,0}\not\equiv0$ for some $i\in I_1$ and recovering individual limits through Lemma~\ref{grp:synchronization}. Under weak heterogeneity, if $u_{i,0}\not\equiv0$ for some $i$, Theorem~\ref{wN:thm} selects the class with diffusion rate $\min\{d_i:u_{i,0}\not\equiv0\}$.

For arbitrary distinct diffusion rates, the remaining question is whether every solution with $u_{1,0}\not\equiv0$ converges to $E_1$.

\section*{Declaration} The authors declare that they have no known competing financial interests or personal relationships that could have appeared to influence the work reported in this paper. This manuscript presents original work that has not been published previously and is not under consideration for publication in any other journal. 
\section*{Acknowledgement} This work was supported by the Strategic Priority Research Program of the Chinese Academy of Sciences (Grant No. XDB0900100) and the National Natural Science Foundation of China (Grant Nos. 12531008 and 12331006).

\section*{Declaration of AI Use}  All results and proofs presented in this paper are the original work of the authors. ChatGPT was used solely for language editing, ensuring consistency in the presentation of mathematical concepts, notation, and symbols to avoid ambiguity or confusion, and checking for writing errors and computational oversights. The authors take full responsibility for the content of the paper.

\Needspace{12\baselineskip}


\begin{thebibliography}{99}
\small\raggedright
\bibitem{Hastings}
A.~Hastings,
\emph{Can spatial variation alone lead to selection for dispersal?},
Theoretical Population Biology \textbf{24} (1983), 244--251.
\href{https://doi.org/10.1016/0040-5809(83)90027-8}{doi:10.1016/0040-5809(83)90027-8}.


\bibitem{Dockery}
J.~Dockery, V.~Hutson, K.~Mischaikow, and M.~Pernarowski,
\emph{The evolution of slow dispersal rates: a reaction diffusion model},
Journal of Mathematical Biology \textbf{37} (1998), 61--83.
\href{https://doi.org/10.1007/s002850050120}{doi:10.1007/s002850050120}.


\bibitem{HMP}
V.~Hutson, K.~Mischaikow, and P.~Pol\'a\v{c}ik,
\emph{The evolution of dispersal rates in a heterogeneous time-periodic environment},
Journal of Mathematical Biology \textbf{43} (2001), 501--533.
\href{https://doi.org/10.1007/s002850100106}{doi:10.1007/s002850100106}.


\bibitem{LouMunther}
Y.~Lou and D.~Munther,
\emph{Dynamics of a three species competition model},
Discrete and Continuous Dynamical Systems \textbf{32} (2012), 3099--3131.
\href{https://doi.org/10.3934/dcds.2012.32.3099}{doi:10.3934/dcds.2012.32.3099}.


\bibitem{CantrellLam}
R.~S.~Cantrell and K.-Y.~Lam,
\emph{On the evolution of slow dispersal in multispecies communities},
SIAM Journal on Mathematical Analysis \textbf{53} (2021), 4933--4964.
\href{https://doi.org/10.1137/20M1361419}{doi:10.1137/20M1361419}.
Author version: \href{https://arxiv.org/abs/2008.08498}{arXiv:2008.08498}.


\bibitem{LamLou}
K.-Y.~Lam and Y.~Lou,
\emph{The principal Floquet bundle and the dynamics of fast diffusing communities},
Transactions of the American Mathematical Society \textbf{377} (2024), 1--29.
\href{https://doi.org/10.1090/tran/8975}{doi:10.1090/tran/8975}.


\bibitem{Lunardi}
A.~Lunardi,
\emph{Analytic Semigroups and Optimal Regularity in Parabolic Problems},
Progress in Nonlinear Differential Equations and Their Applications, vol.~16,
Birkh\"auser, Basel, 1995.


\bibitem{Lieberman}
G.~M.~Lieberman,
\emph{Second Order Parabolic Differential Equations},
World Scientific, Singapore, 1996.
\href{https://doi.org/10.1142/3302}{doi:10.1142/3302}.

\bibitem{Mazari}
I.~Mazari,
\emph{Trait selection and rare mutations: The case of large diffusivities},
Discrete and Continuous Dynamical Systems--B \textbf{24} (2019), 6693--6724.
\href{https://doi.org/10.3934/dcdsb.2019163}{doi:10.3934/dcdsb.2019163}.

\bibitem{LamLouBook}
K.-Y.~Lam and Y.~Lou,
\emph{Introduction to Reaction-Diffusion Equations: Theory and Applications
to Spatial Ecology and Evolutionary Biology},
Lecture Notes on Mathematical Modelling in the Life Sciences,
Springer, Cham, 2022.
\href{https://doi.org/10.1007/978-3-031-20422-7}{doi:10.1007/978-3-031-20422-7}.

\end{thebibliography}
\end{document}